\documentclass[12pt,reqno,a4paper]{amsart}
\usepackage[margin=2.8cm]{geometry}
\usepackage{amsmath,amssymb,amsthm}
\usepackage{enumitem}
\usepackage[dvipsnames]{xcolor}
\usepackage[colorlinks=true,linkcolor=blue!50!black,citecolor=blue!50!black,urlcolor=blue!50!black]{hyperref}
\usepackage{comment}

\newtheorem{theorem}{Theorem}

\newtheorem{lemma}{Lemma}[section]
\newtheorem{proposition}[lemma]{Proposition}
\newtheorem{corollary}[lemma]{Corollary}
\newtheorem{conjecture}[lemma]{Conjecture}
\theoremstyle{definition}

\theoremstyle{remark}

\theoremstyle{plain}

\newcommand{\F}{\mathbb{F}}
\newcommand{\Sym}{\mathrm{Sym}}
\newcommand{\core}{\mathrm{core}}

\renewcommand{\exp}{\operatorname{exp}}

\newcommand{\powers}[2]{#1^{p^{#2}}}

\DeclareMathOperator{\Span}{span}
\DeclareMathOperator{\stab}{stab}

\usepackage{graphicx} 

\title{Proof of the Abelian Quotients Conjecture for Finite Groups}
\author[Lee]{Kyu-Hwan Lee}
\address{Department of Mathematics, University of Connecticut \& Korea Institute for Advanced Study}
\email{khlee@math.uconn.edu}

\author[Levkovich-Maslyuk]{Fedor Levkovich-Maslyuk}
\address{Centre for Mathematical Science, City St George’s, University of London, Northampton Square, EC1V
0HB, London, UK}
\email{Fedor.Levkovich-Maslyuk@citystgeorges.ac.uk}

\author[Mirjani\'c]{Viktor Mirjani\'c}
\address{Department of Computer Science and Technology \& Trinity College, University of Cambridge}
\email{vvm22@cam.ac.uk}

\author[Mishra]{Challenger Mishra}
\address{Department of Computer Science and Technology \& Queens' College, University of Cambridge}
\email{cm2099@cam.ac.uk}

\author[Oliver]{Thomas Oliver}
\address{School of Computer Science and Engineering, University of Westminster, London, UK}
\email{T.Oliver@westminster.ac.uk}

\author[Rekv\'enyi]{Kamilla Rekv\'enyi}
\address{Heilbronn Institute for Mathematical Research \& University of Manchester}
\email{kamilla.rekvenyi@manchester.ac.uk}

\author[Saunders]{Neil Saunders}
\address{Centre for Mathematical Science, City St George’s, University of London, Northampton Square, EC1V
0HB, London, UK}
\email{Neil.Saunders.3@citystgeorges.ac.uk}

\date{}

\begin{document}

\maketitle

\begin{abstract}
For a finite group $G$, let $\mu(G)$ be the least degree of a faithful permutation representation of $G$. We prove that $\mu(G/G')\leq\mu(G)$ for every finite $p$-group $G$, which implies that $\mu(G/N)\le\mu(G)$ for all finite groups $G$ and normal subgroups $N$ such that $G/N$ is abelian. This resolves the conjecture originally made by Kov\'acs and Praeger in the affirmative. 
 \end{abstract}

\section{Introduction}

For a finite group $G$, write $\mu(G)$ for the least $n\ge0$ such that $G$ embeds in $\Sym(n)$. As per \cite{J}, this can be phrased as a sum of indexes for a set of subgroups of $G$ as follows:

\begin{equation}
\mu(G) = \min \left\{ \sum_{i=1}^{l} \lvert G:G_{i} \rvert \; : \; \bigcap_{i=1}^{l} \core_{G}(G_{i})=\{1\}\right\}
\end{equation}
for some collection of subgroups $\{G_{1}, \ldots, G_{l}\}$, where $\core_{G}(G_i)=\cap_{g\in G}gG_{i}g^{-1}$ (the largest normal subgroup of $G$ contained in $G_i$). If $X$ is a $G$-set (a finite set with on which $G$ acts by permutations) that affords the minimal faithful permutation degree of $G$, then $|X| = \mu(G)$. Moreover, for a decomposition of $X$ into orbits $X=\sqcup_{i=i}^{l} X_{i}$, we may regard the subgroups $G_{i}$ as stablisers of a point in the respective orbits $X_i$. If $l=1$, then the action of $G$ on $X$ is transitive and $G_1$ is thus a core-free subgroup of $G$. \vspace{5pt}

For $H$ a subgroup of $G$, it is immediate that $\mu(H) \leq \mu(G)$. However, it is well known that $\mu(G/N)$ can exceed $\mu(G)$, sometimes exponentially (see \cite{Neu,EP88} for example, and more recently, \cite{OBPU2025, BSS14}). \vspace{5pt}

In \cite{KP}, Kov\'acs and Praeger proved that $\mu(G/N)\le\mu(G)$ whenever $G/N$ has no nontrivial abelian normal subgroup, and in \cite{HW02}, Holt and Walton placed an absolute upper bound on the minimal degree of a quotient of $G$, showing that there is an absolute constant $c$ such that $\mu(G/N) \leq c^{\mu(G)-1}$ where $c=4.5$. \vspace{5pt}

\noindent In \cite{KP88}, Kov\'acs and Praeger conjectured the following:

\begin{conjecture}[Abelian quotients conjecture]\label{conj}
If $G$ is a finite group and $N\trianglelefteq G$ with $G/N$ abelian, then $\mu(G/N)\le\mu(G)$.
\end{conjecture}
In the same article in which this conjecture first appeared, Kov\'acs and Praeger showed it to be true whenever $G/N$ elementary abelian. Later, Franchi in \cite{Fr} established the conjecture for $p$-groups with an abelian maximal subgroup. In \cite{KP}, Kov\'acs and Praeger showed that if the conjecture were false, then a minimal counterexample, in the sense that $|G|$ and $\mu(G)$ are minimal for which there is a normal subgroup $N$ such that $\mu(G/N) > \mu(G)$, must be a $p$-group with $N=G'$ and $\mu(G/G')=\mu(G)+p$. \vspace{5pt}

Thus, confirming Conjecture~\ref{conj} for $p$-groups immediately implies it for all finite groups, thanks to Kov\'acs and Praeger. This is Theorem~B of this article. A key ingredient in proving this is Theorem~A, which provides an upper on the dimension of a certain coinvariant module for a particular $p$-group action. \vspace{5pt}

\noindent We now state the two main theorems.

\begin{theorem}\label{thm:M}
Let $H$ be a finite $p$-group acting faithfully and transitively on a finite set $Y$. Let $\mathbb{F}_p^Y$ be the linear $H$-module associated to the permutation of $H$ on $Y$, and suppose $V$ be an $H$-invariant subspace of $\F_p^Y$. Then
$$\dim_{\F_p}V/[H,V]\;\le\;\frac{|Y|}{\exp H},$$
where $[H,V] = \Span\{hv - v \; : \; h\in H, v \in V \}$ and  $\exp H$ is the exponent of $H$. 
\end{theorem}

\begin{theorem}\label{thm:AQC}
For every finite $p$-group $G$, we have $\mu(G/G')\le\mu(G)$. Consequently $\mu(G/N)\le\mu(G)$ for every $N\trianglelefteq G$ with $G/N$ abelian.
\end{theorem}

\begin{corollary}\label{cor:all}
Conjecture~\ref{conj} holds for all finite groups. 
\end{corollary}

\paragraph{\bf Organisation of the paper:}
In Section \ref{sec:abelian}, we give another characterisation of the minimal faithful permutation degree for a finite abelian group, which gives us an important Lemma on \emph{degree loss}, Lemma \ref{lem:degree-loss} that will be used in the final stages of the proof of Theorem~B. \vspace{5pt}

Section \ref{sec:M} is devoted to the proof of Theorem~A, which provides a bound of the dimension of a certain coinvariant module for a permutation module of a finite $p$-group. This is an extension of a bound given by Kov\'acs and Newman in \cite{KN88}. In their setting, they obtain the bound $\dim V/[H,V]\leq|Y|/p$ where the denominator of the right hand side comes from a central element of order $p$, which acts semiregularly. We also give some elementary results in permutation group theory in this section - all of which are known, but we include them here for completeness. \vspace{5pt}

Section \ref{sec:B} is devoted to the proof of Theorem~B. The proof goes by way of an induction on the size of a faithful $G$-set $X$ of our $p$-group $G$. Here we use similar techniques to Kov\'acs and Praeger in \cite{KP} where they consider orbits of the socle of $G$. But here, we instead look at a single orbit and define a particular block partition on that orbit, which enables us to invoke  Proposition \ref{prop:thmC'} and induction to bound $\mu(G/G')$.\vspace{5pt}

\paragraph{\bf Acknowledgements \& Statement of AI use}
The authors are grateful to the Heilbronn Institute for Mathematical Research for funding the HIMR Focused Research Grant \emph{Permutation Representations with Pattern Boost}, which was held at City St George's, University of London in May 2026. This abelian quotients conjecture served as the motivating problem of the workshop. \vspace{5pt}

Preliminary experiments were conducted using AlphaEvolve, so we are grateful to Google DeepMind for granting us access. We are also grateful to Alberto Alfarano (Axiom) for useful conversations about PatternBoost (Axplorer). \vspace{5pt}

We obtained a first version of the proof through interaction with ChatGPT (Astra and Sol 6.1) and Claude (Opus 5.5) models. The first version of the proof was verified in lean. We then further worked on refining, understanding, and simplifying the proof through both human and AI involvement. We formalized the proof in Lean using Claude Code and Codex tools. The authors assume full responsibility for the content of this paper.\vspace{5pt}

K.-H.\,L.~is supported by NSF grant DMS-2617278. The work of F.L.-M. is supported in part by STFC grants APP69281 and ST/C004225/1. F.L.-M. is grateful to Anthropic for access to their models through the Claude Team plan for scientists, and to OpenAI for access to their models via ChatGPT for Academic Researchers. V.M.~is supported by a studentship from Trinity College, University of Cambridge. C.M. acknowledges support from the Melete Foundation through the \textit{Conjecture Laboratory} (grant AW00683).

\section{Abelian groups: Johnson's formula and the degree loss} \label{sec:abelian}

Throughout this section, $A$ will be a finite abelian $p$-group. For $j\ge 0$, put
$$
  \powers{A}{j}=\{a^{p^j}:a\in A\}
  \quad \text{and} \quad \ell_j(A)=\log_p|\powers{A}{j}|.
$$
Since $A$ is abelian, the $p^j$-th power map is a homomorphism, so
$\powers{A}{j}$ is a subgroup. In particular, $\powers{A}{0}=A$.
For $j\ge 1$, define $r_j(A)=\ell_{j-1}(A)-\ell_j(A)$. Set $c_1=p$ and $c_j=p^j-p^{j-1}$ for $j\ge 2$, and put
$$
  F(A):=\sum_{j\ge 1}c_jr_j(A).
$$ 

Write $C_{p^a}$ for the cyclic group of order $p^a$. 
By the structure theorem for finite abelian groups, choose a decomposition $A\cong\prod_i C_{p^{a_i}}$ with all $a_i\ge 1$. It is easily seen that 
$r_{j}(A)$ counts the number of cyclic factors of $A$ that have order at least $p^j$; that is $r_{j}(A)=\lvert \{i:a_i\ge j\} \rvert$. \vspace{5pt}

By Johnson's Theorem \cite[Theorem~2]{J}, we know that 
\begin{equation}
\mu(A) = \sum_{i \geq 1} p^{a_i}.
\end{equation}
Moreover we have the following: 

\begin{lemma} \label{lemma:Fmu}
	\begin{itemize}
	\item[(i)] For the cyclic group $C_{p^{a}}$ for $a \geq 1$, we have 
	\begin{equation}\label{eq:cyclic}
	  F(C_{p^a})=p^a.
	\end{equation}
	\item[(ii)] For two finite abelian $p$-groups $F(A \times B) = F(A) + F(B)$. In particular, for $A \cong\prod_i C_{p^{a_i}}$, we have 
	$$
	F(A) = \sum_{i \geq 1} p^{a_i}.
	$$
	\item[(iii)] $F(A) = \mu(A)$ for all finite abelian $p$-groups. 
	\end{itemize}
\end{lemma}

\begin{proof}
	For (i), we observe that $r_{j}(C_{p^a})=1$ for $j  \leq a$, and so 
	\begin{equation}\label{eq:cyclic}
  F(C_{p^a})=p+\sum_{j=2}^{a}(p^j-p^{j-1})=p^a.
\end{equation}
For (ii), we observe that $(A\times B)^{p^j}=A^{p^j}\times B^{p^j}$ and so, taking orders and then logarithms gives
$$
\ell_j(A\times B)
=\log_p\!\bigl(|A^{p^j}|\,|B^{p^j}|\bigr)
=\ell_j(A)+\ell_j(B).
$$
Therefore, for fixed coefficients \(c_j\), we have
$$
F(A\times B)
=\sum_{j\ge1}c_jr_j(A\times B)
=\sum_{j\ge1}c_jr_j(A)+\sum_{j\ge1}c_{j}r_{j}(B)
=F(A)+F(B).
$$
The explicit formula for $F(A)$ follows immediately. \vspace{5pt}
Part (iii) now follows from Johnson's Theorem. 	
\end{proof}

\begin{lemma}[Degree loss]\label{lem:degree-loss}
Let $E\le A$ and, for $j\ge 0$, set $h_j=\log_p|E\cap\powers{A}{j}|$.
Then
$$
  \mu(A)-\mu(A/E)=\sum_{j\ge 1}c_j(h_{j-1}-h_j),
$$
and every summand is nonnegative. In particular, if
$\powers{A}{e}=\{1\}$ for some $e\ge 1$, then
$$
  \mu(A)-\mu(A/E)\le w_e\log_p|E|,
  \quad \text{where} \quad 
  w_e=
  \begin{cases}
    p,& \text{if} \quad  e=1,\\
    p^e-p^{e-1},  & \text{if}   \quad e\ge 2.
  \end{cases}
$$
Consequently, $\mu(A/E)\le\mu(A)$ for every $E\le A$.
\end{lemma}

\begin{proof}
For every $a\in A$, we have $(aE)^{p^j}=a^{p^j}E$.
Thus the quotient map $A\to A/E$ restricts to a surjection from
$\powers{A}{j}$ onto $\powers{(A/E)}{j}$ with kernel
$E\cap\powers{A}{j}$. Equivalently,
$$
  \powers{(A/E)}{j}=\powers{A}{j}E/E
  \cong \powers{A}{j}/(E\cap\powers{A}{j}).
$$
Taking logarithms of orders gives $\ell_j(A/E)=\ell_j(A)-h_j$.
Therefore
$$
  r_j(A)-r_j(A/E)=h_{j-1}-h_j,
$$
and this quantity is non-negative since $\powers{A}{j}$ is a subgroup of $\powers{A}{j-1}$.
By part (iii) of Lemma \ref{lemma:Fmu}, we have 
$$
 \mu(A)-\mu(A/E)=\sum_{j\ge 1}c_j( r_j(A)-r_j(A/E)) = \sum_{j\ge 1}c_j(h_{j-1}-h_j) 
$$
which is the degree-loss formula. \vspace{5pt}

Now for $e$ chosen such that $\powers{A}{e}=\{1\}$, we have $h_j=0$ for $j\ge e$, while
$h_0=\log_p|E|$. Thus differences telescope in the summation to give
$$
  \sum_{j=1}^{e}(h_{j-1}-h_j)=\log_p|E|.
$$
For $e=1$, we have $c_1=p=w_1$. For $e\ge 2$, the
$c_j=p^{j-1}(p-1)$ increase for $j\ge 2$, and
$c_1=p\le p(p-1)=c_2$. Hence $c_j\le w_e$ for $1\le j\le e$,
giving the stated bound.
\end{proof}

\section{Proof of Theorem~A: Coinvariants of submodules of permutation modules}\label{sec:M}

Let $L$ be a finite $p$-group acting on a finite set $Y$. Let 
$$
\mathbb F_p^Y:= \{ f: Y \longrightarrow \mathbb{F}_{p}\}
$$
be the vector space of functions on $Y$. Then $L$ acts on $\mathbb F_p^Y$ via:
$$
(l\cdot f)(y)=f(l^{-1}y).
$$ 
for $l \in L$, $f \in \mathbb F_p^Y$ and $y \in Y$. For an $L$-invariant subspace
$V\subseteq\mathbb F_p^Y$, define
$$
  [L,V] :=\Span_{\mathbb F_p}\{lv-v:l\in L,\ v\in V\}. 
$$
Since $V$ is invariant, we have $[L,V]\subseteq V$, and so we may define:
$$
d_L(V) = \dim_{\mathbb F_p}(V/[L,V]) = \dim V-\dim[L,V].
$$
For $O\subseteq Y$ a subset, we say a function $f\in \mathbb{F}_{p}^{Y}$ is supported on $O$ if it vanishes outside $O$. Write $\mathbf{1}_O$ for the indicator function of $O$. 

\begin{lemma}\label{lem:coinvariant-properties}
Continuing with the notation above: 
\begin{enumerate}
\renewcommand{\labelenumi}{(\roman{enumi})}
\item Suppose $L_0$ is a subgroup of  $L$. Then $d_L(V)\le d_{L_0}(V)$.
\item Let $\phi:\mathbb F_p^Y\to\mathbb F_{p}^{Y}$ is a linear map commuting
with the action of $L$, then
$$
  d_L(V)\le d_L(\phi(V))+d_L(V\cap\ker \phi).
$$
\item Suppose $L=\langle t\rangle$ is cyclic, $O$ is an $L$-orbit, and that $V$
is supported on $O$. Then $d_L(V)\le 1$.
\end{enumerate}
\end{lemma}

\begin{proof}
\textup{(i)} The inclusion $[L_0,V]\subseteq[L,V]$ immediately yields the inequality. \vspace{5pt}

\textup{(ii)} Both $\phi(V)$ and $V\cap\ker \phi$ are $L$-invariant. Applying rank--nullity to the restrictions of $\phi$ to $V$ and $[L,V]$
gives
\begin{align*}
  \dim V &= \dim \phi(V)+\dim(V\cap\ker \phi),\\
  \dim[L,V] &= \dim \phi([L,V])+\dim([L,V]\cap\ker \phi).
\end{align*}
The identity $l\phi(v)-\phi(v)=\phi(lv-v)$ yields $[L,\phi(V)]\subseteq \phi([L,V])$. For $v\in V\cap\ker \phi$, we also have $lv-v\in[L,V]\cap\ker \phi$, so $[L,V\cap\ker \phi]\subseteq[L,V]\cap\ker \phi$. Subtracting the second dimension formula from the first and applying these inclusions gives the result. \vspace{5pt}

\textup{(iii)} Let $\delta=t-1$ act on $\mathbb F_p^Y$. Here $\delta$ is the linear map defined by $\delta(f)=t\cdot f-f$
for $f\in\mathbb F_p^Y$. Since
$\delta(V)\subseteq[L,V]$, the rank-nullity theorem again applied to the restriction of $\delta$ to $V$ gives
$$
  d_L(V)\le\dim V-\dim\delta(V)=\dim(V\cap\ker\delta).
$$
Now every $f\in\ker\delta$ satisfies $f(t^{-1}y)=f(y)$ for all $y\in Y$
and is therefore constant on every $L$-orbit. If further, $f\in V\cap\ker\delta$,
then $f$ vanishes outside $O$ (since $V$ is supported on $O$), and so $f=f(y_0)\mathbf{1}_O$ for some (hence any) $y_0\in O$. Therefore $\dim(V\cap\ker\delta)\le 1$.
\end{proof}

The following Lemmas are standard results in permutation group theory, but will be used in the proof Proposition \ref{prop:thmC'}. 

\begin{lemma}\label{lem:cyclic-orbit-size}
Let $L=\langle t\rangle$ be a finite cyclic $p$-group acting on $Y$.
Let $y_0\in Y$ and $k\ge 0$. If $t^{p^k}y_0\ne y_0$, then
$|Ly_0|\ge p^{k+1}$.
\end{lemma}

\begin{proof}
The orbit $O=Ly_0$ has size $p^j$ for some $j\ge 0$. Since $t$ generates
$L$, the least positive integer $n$ with $t^ny_0=y_0$ is $|O|$. If
$j\le k$, then $|O|$ divides $p^k$, which would give
$t^{p^k}y_0=y_0$. Thus $j\ge k+1$.
\end{proof}

\begin{lemma}\label{lem:conjugate-powers}
Let a group $L$ act on $Y$. Suppose $l\in L$, $m\ge 0$, and $y_0\in Y$ satisfy $l^my_0\ne y_0$.
\begin{enumerate}
\renewcommand{\labelenumi}{(\roman{enumi})}
\item For every $y=hy_0$ in the orbit $Ly_0$ with $h\in L$, we have $(hlh^{-1})^my\ne y$. In particular, if $L$ acts transitively on $Y$, then every point of $Y$ is moved by the $m$-th power of some element of $L$.
\item Suppose $M\trianglelefteq L$ is a normal subgroup and $l\in M$. Then every point of $Ly_0$
is moved by the $m$-th power of some element of $M$.
\end{enumerate}
\end{lemma}

\begin{proof}
For $y=hy_0$, we have $(hlh^{-1})^my=hl^my_0\ne hy_0=y$, which proves (i). For (ii), if $M$ is normal and contains $l$, then $hlh^{-1}\in M$.
\end{proof}

\begin{proposition}\label{prop:thmC'}
Let $L$ be a finite $p$-group acting on a finite set $Y$, and let $k\ge 0$. Let $Y_0\subseteq Y$ be $L$-invariant and suppose that for every $y\in Y_0$ there is an $l\in L$ such that $l^{p^k}y\ne y$. If $V\subseteq\mathbb F_p^Y$ is $L$-invariant and supported on $Y_0$,
then
$$
  d_L(V)p^{k+1}\le |Y_0|.
$$
\end{proposition}

\begin{proof}
The proof goes by way of induction on $|L|$ and, for fixed $L$, we use induction on $|Y_0|$. If $Y_0$ is empty, then $V=0$ and the bound holds.\vspace{5pt}

\emph{Case of a single orbit.}
Let $y_0\in Y_0$ and put $O=Ly_0$. Let $W\subseteq\mathbb F_p^Y$ be an $L$-invariant subspace supported on $O$. Choose $t\in L$ such that $t^{p^k}y_0\ne y_0$. If $L=\langle t\rangle$, then $d_L(W)\le 1$ by Lemma~\ref{lem:coinvariant-properties}(iii) and $|O|\ge p^{k+1}$ by Lemma~\ref{lem:cyclic-orbit-size}. Thus $d_L(W)p^{k+1}\le |O|$. \vspace{5pt}

If $t$ generates a proper subgroup of $L$, choose a proper maximal subgroup $M$ of $L$ containing $t$. The set $O$ and the subspace $W$ are $M$-invariant since $M$ is normal in $L$ (and of index $p$). By Lemma~\ref{lem:conjugate-powers}(ii), every point of $O$ is moved by
the $p^k$-th power of some element of $M$. Since $\lvert M \rvert < \lvert L \rvert$, the induction hypothesis applied to $M$ with support in $O$, together with Lemma~\ref{lem:coinvariant-properties}(i), yields
$$
  d_L(W)p^{k+1}\le d_M(W)p^{k+1}\le |O|.
$$

\emph{Case of several orbits.}
Choose an $L$-orbit $O$ in $Y_0$ and let $P(f)=f\mathbf{1}_O$.
The map $P$ commutes with the action of $L$ because $O$ is
$L$-invariant. By Lemma~\ref{lem:coinvariant-properties}(ii),
$$
  d_L(V)\le d_L(P(V))+d_L(V\cap\ker P).
$$
The subspace $P(V)$ is supported on $O$, so the one-orbit bound gives
$$
d_L(P(V))p^{k+1}\le |O|.
$$
The subspace $V\cap\ker P$ is supported on the $L$-invariant set $Y_0\setminus O$, which still satisfies
the hypothesis on points. The induction hypothesis on $|Y_0|$ gives 
$$
d_L(V\cap\ker P)p^{k+1}\le |Y_0\setminus O|.
$$ 
Adding the bounds gives 
$$
d_L(V)p^{k+1} \leq \left(d_L(V\cap\ker P) +  d_L(P(V))\right)p^{k+1} \leq |Y_0\setminus O| +   |O| = |Y_0|
$$
which completes the proof. 
\end{proof}

\begin{proof}[Proof of Theorem A]
Let $H$ act faithfully and transitively on $Y$, and let $V\subseteq\mathbb F_p^Y$ be $H$-invariant. Choose $g_0\in H$ of maximal order, say $p^n$. Every element order in $H$ is a power of $p$ dividing $p^n$, so $\exp H=p^n$. \vspace{5pt}

If $n=0$, then $d_H(V)\le\dim V\le |Y|$, and we are done. Otherwise, if $n\ge 1$, put $k=n-1$. Then $g_0^{p^k}\ne 1$, so faithfulness ensures that $g_0^{p^k}$ moves some $y_0\in Y$. By transitivity and Lemma~\ref{lem:conjugate-powers}(i), every point of $Y$ is moved by the $p^k$-th power of some element of $H$. Applying Proposition \ref{prop:thmC'} with $L=H$ and $Y_0=Y$ gives
$$
  d_H(V)\exp H=d_H(V)p^{k+1}\le |Y|
$$
which completes the proof.
\end{proof}

\section{Proof of Theorem B}\label{sec:B}

Let $G$ be a finite $p$-group and $G'$ its derived subgroup. We first observe that if $\mu(G/G') \leq \mu(G)$, then $\mu(G/N) \leq \mu(G)$ for all normal subgroups $N$ of $G$ such that $G/N$ is abelian, since in that case, $G'$ is contained in $N$ and $G/N \cong (G/G')/(N/G')$ and so $\mu(G/N) \leq \mu(G/G')$. \vspace{5pt}

\noindent We prove Theorem B by proving the following claim:  \\ 

\noindent\textbf{Claim:} For every finite $p$-group $H$ and every faithful $H$-set $X$, we have $\mu(H/H') \leq |X|$.

\vspace{5pt}



We proceed by strong induction on $m:=|X|$. If $m=0$, faithfulness
forces $H$ to be trivial, so $\mu(H/H')=0$. Now let $m>0$, and
suppose that the claim holds for every finite $p$-group acting
faithfully on a set of size strictly less than $m$. Let $H$ be a
finite $p$-group and $X$ a faithful $H$-set of size $m$. If $H$
admits a faithful action on a set $Y$ with $|Y|<m$, the induction
hypothesis gives $\mu(H/H')\leq |Y|<m$, proving the claim. We may
therefore assume that $X$ is a minimal faithful $H$-set, so
$|X|=\mu(H)=m$. \vspace{5pt}

We now write $G$ for $H$. Thus $G$ is non-trivial,
$|X|=\mu(G)=m$, and it remains to prove that $\mu(G/G')\leq m$. \vspace{5pt}

Let $W$ be any $G$-set of size less than $X$. Let $K$ be the kernel of this action and consider the induced and faithful action of $G/K$ on $W$. Then, by the induction hypothesis, and noting that the abelianisation $(G/K)_{\mathrm{ab}}$ is $(G/K)/(G/K)' \cong G/G'K$, we have: 
$$
\mu((G/K)_{\mathrm{ab}}) = \mu(G/G'K) \leq  |W|. 
$$

If $G$ is abelian, then $\mu(G/G')=\mu(G)\le m$, thus we assume that $G$ is nonabelian. \vspace{5pt}

Choose $g_0\in G$ of maximal order $p^e$, where $e\ge 1$, taking $g_0\in G'$ if $e=1$. Every element order in $G$ divides $p^e$. Since $g_0^{p^{e-1}}\ne 1$ and $X$ is faithful, there is an $x_0\in X$ with $g_0^{p^{e-1}}x_0\ne x_0$. Put $A:=G/G'$. Since every element of $G$ has order dividing $p^e$, we have
$A^{p^e}=\{1\}$. \vspace{5pt}

Put $\Delta=Gx_0$, the $G$-orbit of $x_0$, and set $K_{\Delta}$ to be the kernel of the $G$-action on $\Delta$. Let $T$ be the induced action of $G$ on $\Delta$. For ease of notation, let $|\Delta| = q$. For the set $X\setminus \Delta$ with the natural $G$-action, let $K_{ X\setminus \Delta}$ be the kernel of this action. Let $G_{x_0}= \stab_{G}(x_0)$. Then $[G:G_{x_0}]=q$. \vspace{5pt}

Even though we are assuming that $G$ is nonabelian, it might be still possible that $T$ is abelian, so we deal with this case now. Let $\pi:G \longrightarrow T$ be the natural projection from $G$ to $T$.

\begin{lemma}\label{lem:abelian-orbit}
If $T$ is abelian, then $\mu(G/G')\le m$.
\end{lemma}

\begin{proof}
Since $T$ is abelian, $G'\le K_\Delta$. Consider the homomorphism
\begin{eqnarray*}
\varphi:  G &\longrightarrow& T\times (G/K_{ X\setminus \Delta} )_{\mathrm{ab}} \\
		 g& \longmapsto& \bigl(\pi(g),gG'K_{ X\setminus \Delta} \bigr)
\end{eqnarray*}
noting that $(G/K_{ X\setminus \Delta} )_{\mathrm{ab}} \cong G/K_{ X\setminus \Delta}/(G/K_{ X\setminus \Delta})' \cong G/G'K_{ X\setminus \Delta}$. We have $\ker \varphi = K_\Delta\cap G'K_{ X\setminus \Delta}=G'$. If $g=ck$ belongs to this kernel
with $c\in G'$ and $k\in K_{ X\setminus \Delta}$, then $k=c^{-1}g\in K_\Delta\cap K_{ X\setminus \Delta} =\{1\}$. \vspace{5pt}

Conversely, $G'$ is contained in $\ker \varphi$, it follows that $G/G'$ embeds in
$T\times (G/K_{ X\setminus \Delta} )_{\mathrm{ab}}$. The induction hypothesis gives
$\mu((G/K_{ X\setminus \Delta} )_{\mathrm{ab}})\le m-q$, and the faithful action of $T$ on
$\Delta$ gives $\mu(T)\le q$. Hence $\mu(G/G')\le q+(m-q)=m$.
\end{proof}

From now on, we assume that the induced permutation group $T$ from action of $G$ on $\Delta$ is non-abelian. However, we develop an argument that does not need to reference $T$ directly. \vspace{5pt}

Choose $u\in N_G(G_{x_0})$ of order $p$ modulo $G_{x_0}$, which is possible since the proper subgroup $G_{x_0}$ of the $p$-group $G$ is properly contained in its normaliser. \vspace{5pt}

\paragraph{\bf Compression.}
Consider the subgroup $G_B:=G_{x_0}\langle u\rangle$, which has order $p|G_{x_0}|$ and is the stabiliser of the block 
$$
B:=G_Bx_{0}=\{u^{i}x_{0} \; : \; i \in \{0,\ldots, p-1\}\} 
$$ 
of size $p$. We may assume that the induced action of $G$ on $\Delta$ is imprimitive, for otherwise $|B|=|\Delta|=p$, implying that the induced permutation group $T$ is abelian, and so Lemma \ref{lem:abelian-orbit} covers that case. Set $r=[G:G_B]=q/p$ and consider the $G$-set
$$
  X^{\ast}=(X\setminus\Delta)\sqcup G/G_B
$$
which has size $m-q+r<m$. The kernel of this action is $D:=K_{X \setminus \Delta} \cap\core_G(G_B)$ and we therefore observe that $D$ is normal in $G$ and $D$ is a subgroup of $\core_G(G_B)$. \vspace{5pt}

Set $E:=DG'/G'\le A$.  Let $(G/D)_{\mathrm{ab}}$ denote the abelianisation of $G/D$, thus $(G/D)_{\mathrm{ab}}\cong G/DG'\cong A/E$. Since $G/D$ acts faithfully on $X^{\ast}$, the induction hypothesis applied to $G/D$ and $X^{*}$ yields the following.
\begin{equation}\label{eq:compressed-bound}
  \mu(A/E)\le m-q+r.
\end{equation}

\paragraph{\bf The translation module}
Let $Y$ be the set $G/G_B$ of left cosets of $G_B$ in $G$ (the blocks $gB$, as in $X^{\ast}$), so
$|Y|=r$. Let $G$ act on $Y$ by left multiplication,
and hence on the vector space $ \mathbb{F}_{p}^{Y}$; that is
$$
(g \cdot f)(y) = f(g^{-1} y)
$$
for all $g \in G$, $y\in Y$ and $f \in \mathbb{F}_{p}^{Y}$. Since $G_{x_0}$ is normal of index $p$ in $G_B$, there is a homomorphism $\psi:G_B\to\mathbb{F}_{p}^{+}$ with kernel $G_{x_0}$ (treating $\mathbb{F}_{p}^{+}$ as the additive group of size $p$). Explicitly, $\psi(u^{i}w) = i$ for $i=\{0,\ldots, p-1\}$ and $w \in G_{x_0}$. Thus, we may label individual points $gbx_0$ in block $gB$ (for $b\in G_B$) by $\psi(b)$. More explicitly, the points of the form $gu^{i}x_{0}$ are labelled $i \in \{0,\ldots, p-1\}$. \vspace{5pt}

The following Lemma establishes that the premises of Proposition~\ref{prop:thmC'} are satisfied for $G$ acting on the set $Y=G/G_{B}$.

\begin{lemma}\label{lem:translation-module} With the notation above, we have: 
\leavevmode
\begin{enumerate}
\renewcommand{\labelenumi}{(\roman{enumi})}
\item For fixed $g \in G$, any $d\in D$ preserves the block $gB$ and acts as follows:
$$
d\cdot \left(gu^{i} x_{0}\right) = gu^{i + \psi(g^{-1}dg)} x_{0}
$$

\item For $b\in G_B$, we have $\psi((gb)^{-1}d(gb))=\psi(g^{-1}dg)$. Consequently, setting $\bar f_{d}(gG_B):=\psi(g^{-1}dg)$ articulates a well-defined function on $Y$.

\item The assignment $d\mapsto \bar f_{d}$ defines an injective homomorphism 
$$
\iota: D \longrightarrow \mathbb{F}_{p}^{Y}.
$$ 

\item For $g\in G$ and $d \in D$, we have $g\cdot\bar f_d=\bar f_{gdg^{-1}}$ and so $V:= \iota(D)$ is a $G$-invariant subspace of $ \mathbb{F}_{p}^{Y}$. 
\item With $E=DG'/G'$, we have $\log_p|E|\le d_G(V)$.
\item Let $k=\max(e-2,0)$. Then every point of $Y$ is moved by $g^{p^k}$
for some $g\in G$.
\end{enumerate}
\end{lemma}

\begin{proof}
\textup{(i)} Since $D$ is a subgroup of $\core_G(G_B)$, we have $g^{-1}dg\in G_B$, thus $g^{-1}dg=u^kw$ for some $k \in \{0,\ldots,p-1\}$ and $w \in G_{x_0}$. This implies that $\psi(g^{-1}dg) = k$ Hence:
$$
d gu^{i}x_0 = g u^kw u^{i}x_0 =g u^ku^{i}u^{-i}w u^{i}x_0 = g u^{i + k} x_0 = g u^{i + \psi(g^{-1}dg)} x_0
$$
as required. \vspace{5pt}

\textup{(ii)} If $b\in G_B$, then $(gb)^{-1}d(gb)=b^{-1}(g^{-1}dg)b$, giving $\psi((gb)^{-1}d(gb))=\psi(g^{-1}dg)$ since $\mathbb F_{p}^{+}$ is abelian. Thus if $gG_B = hG_B$, then $h=gb$ for some $b \in G_{B}$ and so $\psi(g^{-1}dg)=\psi(h^{-1}dh)$ immediately follows, showing that $\bar f_{d}(gG_B):=\psi(g^{-1}dg)$ is a well-defined function on $Y = G/G_B$. \vspace{5pt}

\textup{(iii)} For $d,d'\in D$, $\psi$ being a homomorphism gives $\bar f_{dd'}=\bar f_{d}+\bar f_{d'}$, thus $\iota$ is a group homomorphism. For injectivity, suppose that $\iota(d)=\bar f_{d}=0$. Then for any $g\in G$, $g^{-1}dg\in G_{x_0}$, and so $d$ fixes every point $gx_0$ of $\Delta$. In particular, $d \in K_{X \setminus \Delta} \cap K_{\Delta}$, and so $d=1$ by faithfulness of the $G$-action on $X$. This shows also that $D$ is elementary abelian.  \vspace{5pt}

\textup{(iv)} Let $g,h\in G$. Then:
$$
  (g\cdot\bar f_d)(hG_B)
  =\bar f_d(g^{-1}hG_B)
  =\psi(h^{-1}gdg^{-1}h)
  =\bar f_{gdg^{-1}}(hG_B).
$$
Thus, the image $V:=\iota(D)$ is a $G$-invariant subspace of $\mathbb{F}_{p}^{Y}$ since $D$ is normal in $G$.  \vspace{5pt}

\textup{(v)} Put $K=D\cap G'$ and let $W$ be its image in $V$ under $\iota$. By (iii) and (iv), $|D|=p^{\dim V}$ and $|K|=p^{\dim W}$. For $g\in G$ and $d\in D$, 
$$
  g\cdot\bar f_d-\bar f_d=  \bar f_{gdg^{-1}} + \bar f_{d^{-1}}=   \bar f_{gdg^{-1}d^{-1}}\in W,
$$
since $gdg^{-1}d^{-1}\in K$. Hence $[G,V]\subseteq W$. Now the natural surjection $G \longrightarrow G/G'=A$ restricted to $D$ has image $E=DG'/G'$ and kernel $K$, and so 
$$
  \log_p|E|=\dim V-\dim W
  \le\dim V-\dim[G,V]=d_G(V).
$$

\textup{(vi)} First, suppose that $e\ge 2$, so that $k=e-2$. If $g_0^{p^k}$ belonged to $G_B$, its $p$-th power would lie in $\ker\psi=G_{x_0}$. But $(g_0^{p^k})^{p}=g_0^{p^{e-1}}$ moves $x_0$ by assumption. Thus, $g_0^{p^k}$ moves some point of $Y$.  \vspace{5pt}

Now suppose that $e=1$, forcing $k=0$. If $G_B=G$, then $G_{x_0}=\ker\psi$ is normal in $G$ of index $p$, so $G'\le G_{x_0}$, contrary to $g_0\in G'$ moving $x_0$. Hence, there is some $g\in G$ that moves a point of $Y$.  \vspace{5pt}

In both cases, $G$ is transitive in $Y$, so Lemma \ref{lem:conjugate-powers} part (i) now gives the assertion that every point in $Y$ is moved by $g^{p^k}$ for some $g \in G$.
\end{proof}

\paragraph{\bf Finishing the proof of Theorem B}
To finish the proof, we apply Proposition \ref{prop:thmC'} to the action of $G$ on $Y=G/G_B$ with $Y_0=Y$, noting that part (vi) of Lemma ~\ref{lem:translation-module} ensures that the hypotheses of Proposition \ref{prop:thmC'} are satisfied for our scenario. Thus, by Lemma~\ref{lem:translation-module}(v)-(vi) and Proposition \ref{prop:thmC'}, we have:
$$
p^{k+1}\log_p|E| \leq  p^{k+1}d_G(V) \leq  |Y|=r.
$$
Since \(A^{p^e}=\{1\}\), Lemma 2.2 gives
$$
\mu(A)-\mu(A/E)
\le w_e\log_p|E|
\le \frac{w_e}{p^{k+1}}\,r.
$$
Recall that $k=\max(e-2,0)$ and that $w_e$ was defined as: 
$$
w_{e} = \begin{cases}
p& \quad \text{if $e=1$}, \\
(p-1)p^{e-1} & \quad \text{if $e \geq 2$}. \\
\end{cases}
$$

If $e=1$, then $k=0$ and $w_e/p^{k+1}=1$. If $e\ge2$, then $k+1=e-1$ and $w_e/p^{k+1}=p-1$. Thus in either case we have
$$
\mu(A)-\mu(A/E) \leq (p-1)r=q-r,
$$

since $q=pr$. Finally, combining this with \eqref{eq:compressed-bound} gives
$$
\mu(G/G')=\mu(A) \le (m-q+r)+(q-r)=m =\mu(G)
$$
and this completes the induction and proves Theorem~B.

\end{document}